\documentclass[reqno,11pt]{amsart}

\usepackage{amsmath,amssymb,amsthm,mathtools}
\usepackage{geometry}
\usepackage{enumitem}
\usepackage{microtype}
\usepackage{xcolor}
\usepackage{hyperref}
\usepackage{aliascnt}
\usepackage[nameinlink,capitalise,noabbrev]{cleveref}
\usepackage{mathrsfs}

\allowdisplaybreaks

\hypersetup{
  colorlinks=true,
  linkcolor=blue!55!black,
  citecolor=blue!55!black,
  urlcolor=blue!55!black
}

\numberwithin{equation}{section}

\newtheorem{theorem}{Theorem}[section]
\newaliascnt{proposition}{theorem}

\aliascntresetthe{proposition}
\newaliascnt{lemma}{theorem}
\newtheorem{lemma}[lemma]{Lemma}
\aliascntresetthe{lemma}
\newaliascnt{corollary}{theorem}

\aliascntresetthe{corollary}
\newaliascnt{claim}{theorem}

\aliascntresetthe{claim}
\theoremstyle{definition}
\newaliascnt{definition}{theorem}

\aliascntresetthe{definition}
\theoremstyle{remark}
\newaliascnt{remark}{theorem}

\aliascntresetthe{remark}

\crefname{theorem}{Theorem}{Theorems}
\Crefname{theorem}{Theorem}{Theorems}
\crefname{proposition}{Proposition}{Propositions}
\Crefname{proposition}{Proposition}{Propositions}
\crefname{lemma}{Lemma}{Lemmas}
\Crefname{lemma}{Lemma}{Lemmas}
\crefname{corollary}{Corollary}{Corollaries}
\Crefname{corollary}{Corollary}{Corollaries}
\crefname{claim}{Claim}{Claims}
\Crefname{claim}{Claim}{Claims}
\crefname{definition}{Definition}{Definitions}
\Crefname{definition}{Definition}{Definitions}
\crefname{remark}{Remark}{Remarks}
\Crefname{remark}{Remark}{Remarks}

\title{Stability of the Hessian-Sobolev inequality on bounded domains}
\author{Chenlong Wu}
\address{Department of Mathematics, Shantou University, Shantou 515063, P. R. China.}
\email{24clwu@stu.edu.cn}

\date{}

\begin{document}
\pagestyle{plain}

\begin{abstract}
In this paper, we establish quantitative stability estimates for the Hessian-Sobolev inequality on bounded domains in $\mathbb{R}^n$. More precisely, we show that the deficit controls the deviation from the set of extremals, measured by a natural $k$-Hessian analogue of the squared Dirichlet distance. For $1\leq k<n$, our results hold for $1\leq q\leq k+1$ on smooth bounded strictly $(k-1)$-convex domains. In the Monge-Amp\`{e}re case $k=n$, we extend these estimates to the full range $1\leq q<\infty$ on arbitrary bounded convex domains. Moreover, for $1\leq q\leq n+1$, we obtain an explicit stability constant depending only on $n$ and $q$.
\end{abstract}

\medskip
\renewcommand{\subjclassname}
{\textup{2020} Mathematics Subject Classification}

\maketitle

\section{Introduction}

Let $k$ be an integer with $1\le k\le n$, and let $\Omega\subset\mathbb{R}^n$ be a bounded $(k-1)$-convex domain with $C^2$-boundary. Denote by $\Phi_0^k(\Omega)$ the class of $k$-admissible functions that vanish on the boundary $\partial\Omega$. The Hessian-Sobolev inequality states that, for every $u\in \Phi^k_0(\Omega)$,
\begin{equation}\label{e1.1}
\int_{\Omega}(-u)\sigma_{k}(D^2u)\mathrm{d}x\ge S_{k,q}(\Omega)\left\|u\right\|_{L^q(\Omega)}^{k+1},\quad q\in [1,k^*],
\end{equation}
where $S_{k,q}(\Omega)$ stands for the optimal Hessian-Sobolev constant, and $\sigma_j(D^2u)$ denotes the $j$-th elementary symmetric polynomial of the eigenvalues $\lambda_1,\cdots,\lambda_n$ of $D^2 u$. In particular, $\sigma_1(D^2u)=\Delta u$ and $\sigma_n(D^2u)=\det D^2u$. If $2k<n$, the critical exponent is $k^*=n(k+1)/(n-2k)$. If $2k=n$, we may take any finite $k^*>1$, and if $2k>n$, we take $k^*=\infty$. For $k=1$ and $n\ge3$, integration by parts reduces \eqref{e1.1} to the classical Sobolev inequality on $\Omega$,
\begin{equation*}
\left\|\nabla u\right\|_{L^2(\Omega)}^2\ge S_q(\Omega)\left\|u\right\|_{L^q(\Omega)}^{2},\quad q\in \Big[1,\frac{2n}{n-2}\Big].
\end{equation*}
The inequality \eqref{e1.1} was proven in \cite{Tso89} in the convex category. Its full version was subsequently established in \cite{Tru97, Wang94}.

\medbreak
Suppose that the optimal constant in \eqref{e1.1} is attained. Does near equality force $u$ to be close to the set of extremals? To make this question quantitative, one seeks a lower bound for the deficit in terms of the deviation of $u$ from this set. Here the deficit is the difference between the two sides of \eqref{e1.1}. This stability problem has a long history in the study of the classical Sobolev inequality.

\medbreak
For $n\ge 3$, the sharp Sobolev inequality on $\mathbb R^n$ reads
$$\|\nabla u\|_{L^2(\mathbb R^n)}^2 \geq S(n)\|u\|_{L^{\frac{2n}{n-2}}(\mathbb R^n)}^2,
\quad u\in \dot{W}^{1,2}(\mathbb{R}^n).$$
Here $S(n)$ is the optimal constant, and equality holds precisely for functions in the family
$$\mathcal{M}:=\bigg\{c\Big(\frac{\lambda}{\lambda^2+|x-x_0|^2}\Big)^{\frac{n-2}{2}}~\Big|~c\in \mathbb{R},\lambda>0,x_0\in\mathbb{R}^n\bigg\}.$$
In their work on Sobolev inequalities with remainder terms, Brezis and Lieb \cite{BL85} asked whether the Sobolev deficit controls the distance from $u$ to $\mathcal{M}$ in $\dot W^{1,2}(\mathbb{R}^n)$.
In 1991, Bianchi and Egnell \cite{BE91} answered this question affirmatively. They proved that there exists a constant $C(n)>0$ such that
$$\|\nabla u\|_{L^2(\mathbb{R}^n)}^2-S(n)\|u\|_{L^{\frac{2n}{n-2}}(\mathbb{R}^n)}^2\ge C(n)\inf_{v\in\mathcal{M}}\|\nabla(u-v)\|_{L^2(\mathbb{R}^n)}^2$$
for every $u\in \dot{W}^{1,2}(\mathbb{R}^n)$. They also showed that the exponent $2$ on the right-hand side is optimal.

\medbreak
The celebrated result of Bianchi and Egnell naturally led to the question of whether a similar stability estimate holds for the $L^p$-Sobolev inequality in the full range $1<p<n$. A major difficulty in extending their result to $p\ne 2$ lies in the lack of the Hilbert space structure of $\dot{W}^{1,p}(\mathbb{R}^n)$, which plays a crucial role in their argument. In 2009, Cianchi, Fusco, Maggi, and Pratelli \cite{CFMP09} proved a quantitative version of the $L^p$-Sobolev inequality for all $1<p<n$ in which the distance to the set of extremals is measured in $L^{\frac{np}{n-p}}(\mathbb{R}^n)$.
A stronger form of stability, in which the distance is measured at the level of gradients, was subsequently obtained by Figalli and Neumayer \cite{FN19} for $2\le p<n$ and extended by Neumayer \cite{Neu20} to the full range $1<p<n$. However, the optimal stability exponent remained an open problem until the work of Figalli and Zhang \cite{FZ22}, who proved that there exists a positive constant $C(n,p)$ such that
$$\|\nabla u\|_{L^p(\mathbb{R}^n)}^p-S(n,p)\|u\|_{L^{\frac{pn}{n-p}}(\mathbb{R}^n)}^p\ge C(n,p)\|\nabla u\|_{L^p(\mathbb{R}^n)}^{p-\alpha}\inf_{v\in\mathcal{M}_p}\|\nabla(u-v)\|_{L^p(\mathbb{R}^n)}^{\alpha}$$
for every nonzero $u\in\dot{W}^{1,p}(\mathbb{R}^n)$, where $S(n,p)$ and $\mathcal{M}_p$ denote the optimal $L^p$-Sobolev constant and the corresponding set of extremals, respectively, and $\alpha=\max\{2,p\}$. Moreover, they showed that this exponent is optimal.

\medbreak
Beyond the optimal exponent, another natural question concerns the optimal stability constant. In the case $p=2$, Dolbeault, Esteban, Figalli, Frank and Loss \cite{DEFFL25} established an explicit lower bound of the form $\frac{\beta}{n}$ for the best constant in the Bianchi-Egnell inequality, where $\beta>0$ is a universal constant. This bound has the optimal order of decay as $n\to\infty$. On the other hand, K\"{o}nig \cite{Kon23} proved that the optimal stability constant is strictly smaller than the spectral gap constant $\frac{4}{n+4}$ obtained by linearizing about the manifold of Sobolev extremals. In a subsequent work \cite{Kon25}, he further established the existence of a minimizer for the Bianchi-Egnell quotient in every dimension $n\ge 3$.

\medbreak
On a bounded domain, the classical Dirichlet-Poincar\'{e} inequality provides an example for which one can compute the best stability constant exactly. The inequality reads
$$\|\nabla u\|_{L^2(\Omega)}^2\ge \lambda_1(\Omega)\|u\|_{L^2(\Omega)}^2,\quad u\in H^1_0(\Omega),$$
where $\lambda_1(\Omega)$ denotes the first eigenvalue of the Dirichlet Laplacian. In this case, the set of extremals consists precisely of the scalar multiples of a first eigenfunction $u_1$. Moreover, a direct application of the spectral decomposition of the Dirichlet Laplacian yields the following stability estimate
$$\|\nabla u\|_{L^2(\Omega)}^2-\lambda_1(\Omega)\|u\|_{L^2(\Omega)}^2\ge \Big(1-\frac{\lambda_1(\Omega)}{\lambda_2(\Omega)}\Big)\inf_{c\in\mathbb{R}}\|\nabla(u-cu_1)\|_{L^2(\Omega)}^2,$$
where $\lambda_2(\Omega)$ is the second eigenvalue of the Dirichlet Laplacian. The optimality of the constant $1-\frac{\lambda_1(\Omega)}{\lambda_2(\Omega)}$ follows immediately by taking $u$ to be a second eigenfunction.

\medbreak
For the $L^p$-Poincar\'{e} inequality, the stability problem is considerably more delicate owing to the nonlinear nature of the $p$-Laplacian. An early contribution in this direction was made by Fleckinger-Pell\'{e} and Tak\'{a}\v{c} \cite{FT02}, who established an improved Poincar\'{e} inequality for $p>2$ on bounded domains with connected $C^2$-boundary. More recently, Yessirkegenov and Zhangirbayev \cite{YZ2601} obtained an $L^p$-stability estimate for $p\ge 2$ on smooth bounded convex domains, with an explicit dependence of the stability constant on the diameter of the domain. In a subsequent work \cite{YZ2602}, the same authors established the following gradient stability estimate on bounded convex domains for the full range $1<p<\infty$,
$$\|\nabla u\|_{L^p(\Omega)}^p-\lambda_1(\Omega,p)\|u\|_{L^p(\Omega)}^p\ge C(\Omega,p)\|\nabla u\|_{L^p(\Omega)}^{p-\alpha}\inf_{c\in\mathbb{R}}\|\nabla(u-cu_1)\|_{L^p(\Omega)}^{\alpha}$$
for every nonzero $u\in W^{1,p}_0(\Omega)$, where $\lambda_1(\Omega,p)$ is the first eigenvalue of the Dirichlet $p$-Laplacian, $u_1$ is a corresponding first eigenfunction and $\alpha=\max\{2,p\}$. Furthermore, they obtained an explicit positive constant $C(\Omega,p)$ and proved that the exponent $\alpha$ is optimal.

\medbreak
These results suggest asking whether the deficit in \eqref{e1.1} admits a similar lower bound. The first issue
is how to measure the deviation of a $k$-admissible function from the set of extremals. Indeed, for $k\ge 2$, the difference of two $k$-admissible functions need not be $k$-admissible, so one cannot simply evaluate the Hessian energy at their difference. For sufficiently smooth functions $u$ and $v$ vanishing on $\partial\Omega$, integration by parts yields
$$
\int_\Omega|\nabla u-\nabla v|^2\,\mathrm{d}x= \int_\Omega(v-u)(\Delta u-\Delta v)\,\mathrm{d}x.
$$
This identity suggests a natural analogue of the squared Dirichlet distance in the Hessian setting, obtained by replacing the Laplacian on the right-hand side with the $k$-Hessian operator.

\medbreak
In this paper, our main purpose is to extend the stability results for the classical Sobolev inequality to the Hessian-Sobolev inequality \eqref{e1.1}. To state our results, we write $S_{k,q}=S_{k,q}(\Omega)$, and define the Hessian energy and the deficit by
$$\mathcal{E}_k(u):=\int_{\Omega}(-u)\sigma_k(D^2u)\mathrm{d}x, \quad \mathcal{D}_{k,q}(u):=\mathcal{E}_k(u)-S_{k,q}\left\|u\right\|_{L^q(\Omega)}^{k+1}.$$
Throughout this paper, we restrict our attention to functions with finite Hessian energy, unless otherwise stated.
The set of extremals is $\mathcal{M}_{k,q}(\Omega):=\{u\in \Phi^k_0(\Omega)~|~\mathcal{D}_{k,q}(u)=0\}$. We omit $\Omega$ from this notation when the domain is clear.

\medbreak
Suppose that $1\le q\le k+1$ and that $\Omega$ is a bounded strictly $(k-1)$-convex domain. Then $\mathcal{M}_{k,q}(\Omega)=\{c\phi~|~c\ge 0\}$,
where $\phi\in\Phi_0^k(\Omega)$ is the unique $L^q(\Omega)$-normalized extremal. In fact, by \cite[Theorem 0.2 and 5.9]{Jac99}, $\phi$ is an $L^q(\Omega)$-normalized solution to the following Dirichlet problem
\begin{equation}\label{e1.2}
\left\{
\begin{aligned}
&\sigma_k(D^2\phi)=S_{k,q}(-\phi)^{q-1},~\phi<0\quad &&\text{in}~~\Omega,\\
&\phi=0 \quad &&\text{on}~~\partial\Omega.
\end{aligned}
\right.
\end{equation}
When $q=k+1$, $\phi$ is an eigenfunction of the $k$-Hessian operator corresponding to the eigenvalue $S_{k,q}$. In addition, when $k=n$, for any $q\in [1,\infty)$ and bounded convex domain $\Omega$, the Dirichlet problem \eqref{e1.2} admits a unique $L^q(\Omega)$-normalized solution $\phi$ such that $\mathcal{M}_{n,q}(\Omega)=\{c\phi~|~c\ge 0\}$. For related details, see \cite[Theorem 1.1 and 4.2]{Le18} and \cite[Theorem 1.1]{Zhou26}.

\medbreak
Our first two results concern the Monge-Amp\`{e}re case $k=n$.

\begin{theorem}\label{thm1.1}
Let $\Omega\subset\mathbb{R}^n$ be a bounded convex domain. Then for any $u\in \Phi^n_0(\Omega)$ and $q\in [1,n+1]$, there exists a positive explicit constant $\mathcal{C}_{n,q}$ such that
\begin{equation*}
\mathcal{D}_{n,q}(u)\ge \mathcal{C}_{n,q} \inf_{v\in\mathcal{M}_{n,q}}d(u,v),
\end{equation*}
where $d(u,v)$ is defined as
\begin{equation*}
d(u,v):=\int_{\Omega}(u-v)(\det D^2v-\det D^2u)\,\mathrm{d}x.
\end{equation*}
\end{theorem}

\begin{theorem}\label{thm1.2}
Let $\Omega\subset\mathbb{R}^n$ be a bounded convex domain. Then for any $u\in \Phi^n_0(\Omega)$ and $q\in (n+1,\infty)$, there exists a positive constant $\mathcal{C}_{n,q}(\Omega)$ such that
\begin{equation*}
\mathcal{D}_{n,q}(u)\ge \mathcal{C}_{n,q}(\Omega)\inf_{v\in\mathcal{M}_{n,q}}d(u,v),
\end{equation*}
where $d(u,v)$ has the same definition as in Theorem \ref{thm1.1}.
\end{theorem}

The next result extends Theorem \ref{thm1.1} to the case $2\le k<n$.

\begin{theorem}\label{thm1.3}
Let $2\le k<n$, and let $\Omega\subset\mathbb{R}^n$ be a smooth bounded strictly $(k-1)$-convex domain. Then for any $u\in \Phi^k_0(\Omega)$ and $q\in [1,k+1]$, there exists a positive constant $\mathcal{C}_{k,q}(\Omega)$ such that
\begin{equation*}
\mathcal{D}_{k,q}(u)\ge \mathcal{C}_{k,q}(\Omega)\inf_{v\in\mathcal{M}_{k,q}}d_k(u,v),
\end{equation*}
where $d_k(u,v)$ is defined as
\begin{equation*}
d_k(u,v):=\int_{\Omega}(u-v)\big(\sigma_k(D^2v)-\sigma_k(D^2u)\big)\,\mathrm{d}x.
\end{equation*}
\end{theorem}

The main structure of this paper is as follows. In Section 2, we present some necessary definitions and preliminaries, including $k$-admissible functions and $k$-Hessian measures. In Section 3, we prove Theorems \ref{thm1.1} and \ref{thm1.3}, while the proof of Theorem \ref{thm1.2} is given in Section 4.

\section{Preliminaries}

For the subsequent discussion, we review some requisite definitions and concepts.

\subsection{$k$-admissible functions}

The G{\aa}rding cone $\Gamma_k$ in $\mathbb{R}^n$ is defined by
$$\Gamma_k:=\{\lambda\in\mathbb{R}^n~|~\sigma_j(\lambda)>0,~j=1,2,\cdots,k\},$$
where
$$\sigma_j(\lambda):=\sum_{1\le i_1<\cdots<i_j\le n}\lambda_{i_1}\cdots\lambda_{i_j}$$
stands for the $j$-th elementary symmetric polynomial of $\lambda_1,\cdots,\lambda_n$.
A bounded smooth domain $\Omega\subset\mathbb{R}^n$ is $k$-convex if the vector $\kappa=(\kappa_1,\cdots,\kappa_{n-1})$ of principal curvature of $\partial\Omega$ belongs to $\overline{\Gamma}_{k}\subset\mathbb{R}^{n-1}$ at every boundary point. A function $u\in C^2(\Omega)\cap C(\overline{\Omega})$ is called a $k$-admissible function if $\lambda(D^2u(x))\in \overline{\Gamma}_{k}$ for every $x\in\Omega$. In particular, $1$-admissible functions are subharmonic, and $n$-admissible functions are convex. As above, we denote by $\Phi^k_0(\Omega)$ the set of $k$-admissible functions vanishing on the boundary $\partial\Omega$. Therefore, for any $u\in \Phi^k_0(\Omega)$, it follows from the maximum principle that $u\le 0$ in $\Omega$.

\medbreak
Furthermore, the definition of $k$-admissible functions can be extended to continuous functions. More precisely, a continuous function $u\in C(\overline{\Omega})$ is called $k$-admissible if
$$\sigma_j(D^2u)=\sigma_j(\lambda(D^2u))\ge 0,\quad j=1,\cdots,k$$
holds in the viscosity sense.

\subsection{$k$-Hessian measures}

We now review some fundamental concepts of Hessian measures. For more details, we refer to the papers by Trudinger and Wang \cite{TW9702}.

\medbreak
For a $k$-admissible function $u$ defined on $\Omega$, there exists a unique nonnegative Borel measure $\mu_k[u]$ satisfying the following properties:

\medbreak
\noindent (1) If $u\in C^2(\Omega)$, then for every Borel set $E\subset\Omega$, we have
$$\int_{E}\mathrm{d}\mu_k[u]=\int_{E}\sigma_k(D^2u)\mathrm{d}x.$$

\medbreak
\noindent (2) If a sequence of $k$-admissible functions $\{u_j\}$ converges to $u$ in $L^1_{loc}(\Omega)$, then the associated measures $\mu_k[u_j]$ converge weakly to $\mu_k[u]$.

\medbreak
\noindent The nonnegative Borel measure $\mu_k[u]$ satisfying the above properties is referred to as the $k$-Hessian measure corresponding to the $k$-admissible function $u$. In particular, when $k=n$, we call $\mu_{\mathrm{MA}}[u]:=\mu_n[u]$ the Monge-Amp\`{e}re measure associated with the convex function $u$.

\medbreak
For a $k$-admissible function $u\in C(\overline{\Omega})$, we may also characterize its associated $k$-Hessian measure via smooth approximation. More precisely, we may take a sequence of smooth $k$-admissible functions $\{u_j\}$ approximating $u$ such that
$$\int_{\Omega}\eta\mathrm{d}\mu_k[u]=\lim_{j\to\infty}\int_{\Omega}\eta\sigma_k(D^2u_j)\mathrm{d}x$$
for any test function $\eta\in C^{\infty}_0(\Omega)$.

\medbreak
We also consider the larger class
$$\mathbf{E}^k_0(\Omega):=\{u\in C(\overline{\Omega})~\text{be}~k\text{-convex}~|~u=0~\text{on}~\partial\Omega,~\mathcal{E}_k(u)<\infty\},$$
where the energy $\mathcal{E}_k(u)$ is understood in the sense of the $k$-Hessian measure, that is, $\mathcal{E}_k(u)=\int_{\Omega}(-u)\mathrm{d}\mu_k[u]$. Then the Hessian-Sobolev inequality \eqref{e1.1} holds for all $u\in \mathbf{E}^k_0(\Omega)$. As will be shown subsequently, the assertions of Theorems \ref{thm1.1}-\ref{thm1.3} remain valid in $\mathbf{E}^k_0(\Omega)$.

\section{Stability estimates for the case $1\le q\le k+1$}

In this section, we shall prove Theorem \ref{thm1.1} and Theorem \ref{thm1.3}.

\medbreak
Let $k=2,\cdots, n$ and $\Omega$ satisfy the assumptions of Theorem \ref{thm1.1} or Theorem \ref{thm1.3}, and let $w$ be an $L^q(\Omega)$-normalized solution of the Dirichlet problem \eqref{e1.2}. By homogeneity, it suffices to consider $u\in\Phi^k_0(\Omega)$ satisfying $\left\|u\right\|_{L^q(\Omega)}=1$. Write
$$v:=-u, \quad \mathcal{S}:=S_{k,q}(\Omega), \quad \mathcal{D}(u):=\mathcal{E}_k(u)-\mathcal{S}.$$
As in Section 2, $\mu_k[u]$ and $\mu_k[w]$ denote the corresponding $k$-Hessian measures. For a symmetric matrix $A\in\mathbb{R}^{n\times n}$, define the Newton
tensor $T_k(A)=\big[T_k^{ij}(A)\big]$ by
$$T_k^{ij}(A):=\frac{\partial \sigma_k(A)}{\partial A_{ij}}.$$
In particular, $T_n(A)=\mathrm{cof}(A)$ denotes the cofactor matrix of $A$.

\medbreak
For $t\in[0,1]$, let $w_t:=(1-t)w+t u$. We use the normalized mixed $k$-Hessian measures
$$\mathrm{d}\mu_{k,j}:=\sigma_k\big(\underbrace{D^2u,\dots,D^2u}_{k-j}, \underbrace{D^2w,\dots,D^2w}_{j}\big)\mathrm{d}x, \quad j=0,1,\cdots,k.$$
Thus $\mathrm{d}\mu_{k,0}=\mathrm{d}\mu_{k}[u]$ and $\mathrm{d}\mu_{k,k}=\mathrm{d}\mu_{k}[w]$. The corresponding expansion is
$$\mathrm{d}\mu_k[w_t]=\sum_{j=0}^k\binom{k}{j}t^{k-j}(1-t)^j\mathrm{d}\mu_{k,j}.$$
Similarly, define the normalized mixed Newton tensors by
$$T_{k,j}:=T_{k}(\underbrace{D^2u,\dots,D^2u}_{k-1-j}, \underbrace{D^2w,\dots,D^2w}_{j}\big), \quad j=0,1,\cdots,k-1.$$
Then $T_{k,0}=T_k(D^2u)$, $T_{k,k-1}=T_k(D^2w)$ and
$$T_k(D^2w_t)=\sum_{j=0}^{k-1}\binom{k-1}{j}t^{k-1-j}(1-t)^jT_{k,j}.$$
By \cite[Part III, formulas (2.8), (2.10), and (2.13)]{TW9702}, each $T_{k,j}$ is positive semidefinite and satisfies
\begin{equation}\label{e3.1}
\begin{aligned}
\mathrm{d}\mu_{k,j}=\frac{1}{k}T_{k,j}^{lm}\partial_{lm}u\mathrm{d}x,\quad \mathrm{d}\mu_{k,j+1}=\frac{1}{k}T_{k,j}^{lm}\partial_{lm}w\mathrm{d}x,\quad \partial_lT_{k,j}^{lm}=0
\end{aligned}
\end{equation}
for $j=0,1,\cdots,k-1$, with summation over repeated indices.

\medbreak
We begin with $k=n$. The proof of Theorem \ref{thm1.1} uses the following weighted Brascamp-Lieb inequality of Nguyen~\cite[Theorem 9]{Ngu14}.

\begin{lemma}\label{lem3.1}
Let $\Omega\subset\mathbb{R}^n$ be a compact convex set, and let $\varphi$ be a positive concave function defined on $\Omega$. For any $p>-1$, define the probability measure
$$\mathrm{d}\mu_p(x):=\frac{\varphi^{p}(x)\mathrm{d}x}{\int_{\Omega}\varphi^{p}(x)\mathrm{d}x}.$$
Then every locally Lipschitz function $f\in L^2(\Omega;\mu_{p})$ satisfies
\begin{equation*}
\begin{aligned}
\mathrm{Var}_{\mu_p}(f)\le \frac{1}{p+1}\int_{\Omega}\varphi(-D^2\varphi)^{-1}\nabla f\cdot\nabla f\,\mathrm{d}\mu_p,
\end{aligned}
\end{equation*}
where the variance of $f$ with respect to a probability measure $\mu$ is
$$\mathrm{Var}_{\mu}(f):=\int_{\Omega}\Big(f-\int_{\Omega}f\mathrm{d}\mu\Big)^2\mathrm{d}\mu.$$
\end{lemma}

The next lemma gives the two estimates we need for Theorem \ref{thm1.1}.

\begin{lemma}\label{lem3.2}
Let $r:=\frac{v}{\left|w\right|}$, let $1\le q<\infty$, and let $\mathrm{d}\nu:=\left|w\right|^{q}\mathrm{d}x$, which is a probability measure on $\Omega$. Then
\begin{equation}\label{e3.2}
\begin{aligned}
\int_{\Omega}\left|w\right|\det D^2u\,\mathrm{d}x\ge \int_{\Omega}\frac{v^{n}}{\left|w\right|^{n-1}}\det D^2 w\,\mathrm{d}x
\end{aligned}
\end{equation}
and
\begin{equation}\label{e3.3}
\begin{aligned}
\int_{\Omega}v\det D^2u\,\mathrm{d}x\ge& \mathcal{S}\int_{\Omega}r^{n+1}\mathrm{d}\nu+\frac{4}{(n+1)^2}\int_{\Omega}w^2\mathrm{cof}(D^2w)\nabla r^{\frac{n+1}{2}}\cdot\nabla r^{\frac{n+1}{2}}\mathrm{d}x.
\end{aligned}
\end{equation}
\end{lemma}

\begin{proof}
For $j=0,\ldots,n$, write $\mathrm{d}\mu_j:=d\mu_{n,j}$ for the normalized mixed Monge-Amp\`{e}re measures.
In particular, $\mathrm{d}\mu_0=\mathrm{d}\mu_{\mathrm{MA}}[u]$ and $\mathrm{d}\mu_n=\mathrm{d}\mu_{\mathrm{MA}}[w]$.
For $j=0,\ldots,n-1$, write $M_j:=T_{n,j}$ for the normalized mixed cofactor matrices.
Thus $M_0=\mathrm{cof}(D^2u)$ and $M_{n-1}=\mathrm{cof}(D^2w)$. By virtue of \eqref{e3.1}, $M_j$ is positive semidefinite and
$$\mathrm{d}\mu_j=\frac{1}{n}M_j^{kl}\partial_{kl}u\mathrm{d}x,\quad \mathrm{d}\mu_{j+1}=\frac{1}{n}M_j^{kl}\partial_{kl}w\mathrm{d}x,\quad \partial_kM_j^{kl}=0$$
for $j=0,1,\cdots,n-1$. In divergence form, these identities give
\begin{equation}\label{e3.4}
\begin{aligned}
\mathrm{d}\mu_j=\frac{1}{n}\mathrm{div}(M_j\nabla u)\mathrm{d}x, \quad \mathrm{d}\mu_{j+1}=\frac{1}{n}\mathrm{div}(M_j\nabla w)\mathrm{d}x.
\end{aligned}
\end{equation}

Let $p\ge 1$ be an arbitrary integer. Integrating by parts in \eqref{e3.4}, we obtain
\begin{equation}\label{e3.5}
\begin{aligned}
\int_{\Omega}\frac{v^p}{\left|w\right|^{p-1}}\mathrm{d}\mu_j&=\frac{1}{n}\int_{\Omega}(M_j\nabla v)\cdot\nabla\Big(\frac{v^p}{|w|^{p-1}}\Big)\mathrm{d}x\\
&=\frac{p}{n}\int_{\Omega}r^{p-1}M_j\nabla v\cdot\nabla v\,\mathrm{d}x+\frac{p-1}{n}\int_{\Omega}r^{p}M_j\nabla v\cdot\nabla w\,\mathrm{d}x
\end{aligned}
\end{equation}
and
\begin{equation}\label{e3.6}
\begin{aligned}
\int_{\Omega}\frac{v^{p+1}}{\left|w\right|^{p}}\mathrm{d}\mu_{j+1}&=\frac{1}{n}\int_{\Omega}(M_j\nabla |w|)\cdot\nabla\Big(\frac{v^{p+1}}{|w|^{p}}\Big)\mathrm{d}x\\
&=-\frac{p+1}{n}\int_{\Omega}r^{p}M_j\nabla v\cdot\nabla w\,\mathrm{d}x-\frac{p}{n}\int_{\Omega}r^{p+1}M_j\nabla w\cdot\nabla w\,\mathrm{d}x.
\end{aligned}
\end{equation}
Subtracting \eqref{e3.6} from \eqref{e3.5} gives
\begin{equation*}
\begin{aligned}
\int_{\Omega}\frac{v^p}{\left|w\right|^{p-1}}\mathrm{d}\mu_j-\int_{\Omega}\frac{v^{p+1}}{\left|w\right|^{p}}\mathrm{d}\mu_{j+1}=\frac{p}{n}\int_{\Omega}r^{p-1}M_j(\nabla v+r\nabla w)\cdot(\nabla v+r\nabla w)\mathrm{d}x.
\end{aligned}
\end{equation*}
Since $\nabla v+r\nabla w=\left|w\right|\nabla r$, we conclude that
\begin{equation}\label{e3.7}
\begin{aligned}
\int_{\Omega}\frac{v^p}{\left|w\right|^{p-1}}\mathrm{d}\mu_j-\int_{\Omega}\frac{v^{p+1}}{\left|w\right|^{p}}\mathrm{d}\mu_{j+1}=\frac{p}{n}\int_{\Omega}w^2r^{p-1}M_j\nabla r\cdot\nabla r \mathrm{d}x\ge 0.
\end{aligned}
\end{equation}

To prove \eqref{e3.2}, we first integrate by parts to obtain
\begin{equation}\label{e3.8}
\begin{aligned}
\int_{\Omega}\left|w\right|\mathrm{d}\mu_0=-\frac{1}{n}\int_{\Omega}M_0\nabla w\cdot\nabla v\mathrm{d}x=\int_{\Omega}v\mathrm{d}\mu_1.
\end{aligned}
\end{equation}
Taking $p=j$ in \eqref{e3.7} for $j=1,\ldots,n-1$ gives
\begin{equation*}
\begin{aligned}
\int_{\Omega}\frac{v^j}{\left|w\right|^{j-1}}\mathrm{d}\mu_j-\int_{\Omega}\frac{v^{j+1}}{\left|w\right|^{j}}\mathrm{d}\mu_{j+1}=\frac{j}{n}\int_{\Omega}w^2r^{j-1}M_j\nabla r\cdot\nabla r \mathrm{d}x.
\end{aligned}
\end{equation*}
Summing over $j$ and using \eqref{e3.8}, we find that
\begin{equation*}
\begin{aligned}
\int_{\Omega}\left|w\right|\det D^2u\mathrm{d}x=\int_{\Omega}\frac{v^n}{\left|w\right|^{n-1}}\mathrm{d}\mu_{n}+\frac{1}{n}\sum_{j=1}^{n-1}j\int_{\Omega}w^2r^{j-1}M_j\nabla r\cdot\nabla r\mathrm{d}x.
\end{aligned}
\end{equation*}
The nonnegativity of the summands gives \eqref{e3.2}.

\medbreak
We now prove the second inequality. Take $p=j+1$ in \eqref{e3.7} for $j=0,1,\cdots,n-1$. Then
\begin{equation*}
\begin{aligned}
\int_{\Omega}\frac{v^{j+1}}{\left|w\right|^{j}}\mathrm{d}\mu_j-\int_{\Omega}\frac{v^{j+2}}{\left|w\right|^{j+1}}\mathrm{d}\mu_{j+1}=\frac{j+1}{n}\int_{\Omega}w^2r^{j}M_j\nabla r\cdot\nabla r \mathrm{d}x.
\end{aligned}
\end{equation*}
Summing the above identity over $j$ from $0$ to $n-1$ immediately yields
\begin{equation}\label{e3.9}
\begin{aligned}
\mathcal{E}_n(u)&=\int_{\Omega}\frac{v^{n+1}}{\left|w\right|^{n}}\det D^2w\,\mathrm{d}x+\frac{1}{n}\sum_{j=0}^{n-1}(j+1)\int_{\Omega}w^2r^{j}M_j\nabla r\cdot\nabla r\, \mathrm{d}x\\
&\ge \int_{\Omega}\frac{v^{n+1}}{\left|w\right|^{n}}\det D^2w\,\mathrm{d}x+\int_{\Omega}w^2r^{n-1}\mathrm{cof}(D^2w)\nabla r\cdot\nabla r\,\mathrm{d}x.
\end{aligned}
\end{equation}
Since $\nabla r^{\frac{n+1}{2}}=\frac{n+1}{2}r^{\frac{n-1}{2}}\nabla r$, we have
\begin{equation}\label{e3.10}
\begin{aligned}
r^{n-1}\mathrm{cof}(D^2w)\nabla r\cdot\nabla r=\frac{4}{(n+1)^2}\mathrm{cof}(D^2w)\nabla r^{\frac{n+1}{2}}\cdot \nabla r^{\frac{n+1}{2}}.
\end{aligned}
\end{equation}
Moreover, \eqref{e1.2} yields
\begin{equation}\label{e3.11}
\begin{aligned}
\int_{\Omega}\frac{v^{n+1}}{\left|w\right|^{n}}\det D^2w\,\mathrm{d}x=\mathcal{S}\int_{\Omega}\frac{v^{n+1}}{\left|w\right|^{n}}\left|w\right|^{q-1}\mathrm{d}x=\mathcal{S}\int_{\Omega}r^{n+1}\mathrm{d}\nu.
\end{aligned}
\end{equation}
Substituting \eqref{e3.10} and \eqref{e3.11} into \eqref{e3.9}, we complete the proof of \eqref{e3.3}.

\medbreak
To justify the integrations by parts near the boundary, consider the cutoff functions $v_{\varepsilon}:=(v-\varepsilon)_+$ and the sets
$\Omega_{\varepsilon}:=\{x\in\Omega~|~v(x)>\varepsilon\}$ for sufficiently small $\varepsilon>0$. We carry out the preceding calculation with $v_{\varepsilon}$ on $\Omega_{\varepsilon}$ and then let $\varepsilon\downarrow0$, using Fatou's lemma and the monotone convergence theorem.
\end{proof}

\noindent \textbf{Remark}. Lemma \ref{lem3.2} extends to continuous convex functions $u\in \mathbf{E}^n_0(\Omega)$ by smooth approximation and local weak convergence of mixed Monge-Amp\`{e}re measures.

\medbreak
\noindent \textbf{The proof of Theorem \ref{thm1.1}}. We distinguish two ranges of $q$.

\medbreak
\noindent\textbf{Case 1: $1\le q\le \frac{n+1}{2}$}. By \eqref{e3.2} and the arithmetic-geometric mean inequality
\begin{equation}\label{e3.12}
\begin{aligned}
d(u,w)&=\mathcal{E}_n(u)+\mathcal{S}-\int_{\Omega}v\det D^2w\,\mathrm{d}x-\int_{\Omega}\left|w\right|\det D^2u\,\mathrm{d}x\\
&\le \mathcal{D}(u)+\mathcal{S}\bigg(2-\int_{\Omega}\Big(\frac{v}{\left|w\right|}+\frac{v^n}{\left|w\right|^n}\Big)\left|w\right|^q\mathrm{d}x\bigg)\\
&\le \mathcal{D}(u)+\mathcal{S}\bigg(2-2\int_{\Omega}r^{\frac{n+1}{2}}\mathrm{d}\nu\bigg).
\end{aligned}
\end{equation}
Since $q\le\frac{n+1}{2}$ and $\int_{\Omega}r^q\mathrm{d}\nu=1$, Jensen's inequality gives
\begin{equation*}
\begin{aligned}
\int_{\Omega}r^{\frac{n+1}{2}}\mathrm{d}\nu=\int_{\Omega}(r^q)^{\frac{n+1}{2q}}\mathrm{d}\nu\ge \Big(\int_{\Omega}r^{q}\mathrm{d}\nu\Big)^{\frac{n+1}{2q}}=1.
\end{aligned}
\end{equation*}
It follows from \eqref{e3.12} that $\mathcal{D}(u)\ge d(u,w)$. Removing the normalization by homogeneity, we obtain
\begin{equation*}
\begin{aligned}
\int_{\Omega}(-u)\det D^2u\,\mathrm{d}x-S_{n,q}\left\|u\right\|_{L^q(\Omega)}^{n+1}\ge \inf_{w\in\mathcal{M}_{n,q}}d(u,w)
\end{aligned}
\end{equation*}
for all $u\in\Phi^n_0(\Omega)$ and $1\le q\le (n+1)/2$.

\medbreak
\noindent\textbf{Case 2: $\frac{n+1}{2}<q\le n+1$}. Since $\mathrm{cof}(D^2w)=(\det D^2w)(D^2w)^{-1}=\mathcal{S}(-w)^{q-1}(D^2w)^{-1}$, Lemma \ref{lem3.1} applied with $\varphi=|w|$, $p=q$ and $f=r^{\frac{n+1}{2}}$ gives
\begin{equation*}
\begin{aligned}
(q+1)\bigg[\int_{\Omega}r^{n+1}\mathrm{d}\nu-\Big(\int_{\Omega}r^{\frac{n+1}{2}}\mathrm{d}\nu\Big)^2\bigg]&\le \int_{\Omega}\left|w\right|(D^2w)^{-1}\nabla r^{\frac{n+1}{2}}\cdot\nabla r^{\frac{n+1}{2}}\mathrm{d}\nu\\
&=\frac{1}{\mathcal{S}}\int_{\Omega}w^2\mathrm{cof}(D^2w)\nabla r^{\frac{n+1}{2}}\cdot\nabla r^{\frac{n+1}{2}}\mathrm{d}x.
\end{aligned}
\end{equation*}
Combining this estimate with \eqref{e3.3} yields
\begin{equation}\label{e3.13}
\begin{aligned}
\frac{\mathcal{E}_n(u)}{\mathcal{S}}\ge \int_{\Omega}r^{n+1}\mathrm{d}\nu+\frac{4(q+1)}{(n+1)^2}\bigg[\int_{\Omega}r^{n+1}\mathrm{d}\nu-\Big(\int_{\Omega}r^{\frac{n+1}{2}}\mathrm{d}\nu\Big)^2\bigg].
\end{aligned}
\end{equation}
The weighted arithmetic-geometric mean inequality gives
$$r^q\le \frac{2(n+1-q)}{n+1}r^{\frac{n+1}{2}}+\frac{2q-n-1}{n+1}r^{n+1},\quad \frac{n+1}{2}\le q\le n+1.$$
Integrating with respect to $\nu$ and using the normalization, we obtain
\begin{equation}\label{e3.14}
\begin{aligned}
\int_{\Omega}r^{n+1}\mathrm{d}\nu-1\ge \frac{2(n+1-q)}{2q-n-1}\Big(1-\int_{\Omega}r^{\frac{n+1}{2}}\mathrm{d}\nu\Big).
\end{aligned}
\end{equation}
Set $\beta:=\frac{4(q+1)}{(n+1)^2}$. Since $0\le\int_{\Omega} r^{\frac{n+1}{2}}\mathrm{d}\nu\le1$ by H\"older's inequality, \eqref{e3.13} implies
\begin{equation*}
\begin{aligned}
\frac{\mathcal{D}(u)}{\mathcal{S}}&\ge (1+\beta)\Big(\int_{\Omega}r^{n+1}\mathrm{d}\nu-1\Big)+\beta\Big[1-\Big(\int_{\Omega}r^{\frac{n+1}{2}}\mathrm{d}\nu\Big)^2\Big]\\
&\ge (1+\beta)\Big(\int_{\Omega}r^{n+1}\mathrm{d}\nu-1\Big)+\beta\Big(1-\int_{\Omega}r^{\frac{n+1}{2}}\mathrm{d}\nu\Big).
\end{aligned}
\end{equation*}
Together with \eqref{e3.14}, this yields
\begin{equation*}
\begin{aligned}
(2q-n-1)\frac{\mathcal{D}(u)}{\mathcal{S}}\ge [2(n+1-q)+(n+1)\beta]\Big(1-\int_{\Omega}r^{\frac{n+1}{2}}\mathrm{d}\nu\Big).
\end{aligned}
\end{equation*}
Hence, we have
\begin{equation*}
\begin{aligned}
\alpha \mathcal{D}(u)\ge \mathcal{S}\Big(1-\int_{\Omega}r^{\frac{n+1}{2}}\mathrm{d}\nu\Big),\quad \alpha:=\frac{(2q-n-1)}{2(n+1-q)+(n+1)\beta}.
\end{aligned}
\end{equation*}
By virtue of \eqref{e3.12}, it follows at once that
\begin{equation*}
\begin{aligned}
\mathcal{D}(u)\ge \frac{1}{2\alpha+1}d(u,w).
\end{aligned}
\end{equation*}
Therefore, for every $u\in\Phi^n_0(\Omega)$ and $q\in (\frac{n+1}{2}, n+1]$, we obtain the following stability estimate
\begin{equation*}
\begin{aligned}
\int_{\Omega}(-u)\det D^2u\mathrm{d}x-S_{n,q}\left\|u\right\|_{L^q(\Omega)}^{n+1}\ge \gamma(n,q)\inf_{w\in\mathcal{M}_{n,q}}d(u,w),
\end{aligned}
\end{equation*}
where $\gamma(n,q)=(2\alpha+1)^{-1}$ is an explicit constant depending only on $n$ and $q$. This completes the proof.\qed

\medbreak
We now turn to the cases $k=2,\cdots, n-1$. By a similar argument, Lemma \ref{lem3.2} also holds for $k$-Hessian measures. Unlike the case $k=n$, we cannot directly apply Lemma \ref{lem3.1} to obtain

\begin{equation*}
\begin{aligned}
(q+1)\mathcal{S}\bigg[\int_{\Omega}r^{k+1}\mathrm{d}\nu-\Big(\int_{\Omega}r^{\frac{k+1}{2}}\mathrm{d}\nu\Big)^2\bigg]\le \int_{\Omega}w^2T_{k}(D^2w)\nabla r^{\frac{k+1}{2}}\cdot\nabla r^{\frac{k+1}{2}}\mathrm{d}x
\end{aligned}
\end{equation*}
when $k<n$. The following weighted Poincar\'{e} inequality supplies the estimate we need.

\begin{lemma}\label{lem3.3}
Let $\Omega\subset\mathbb{R}^n$ be smooth bounded strictly $(k-1)$-convex domain and $\mathrm{d}\nu=|w|^q\mathrm{d}x$ with $q>1$. Then, for any locally Lipschitz function $\varphi\in L^2(\Omega;\mathrm{d}\nu)$, we have
\begin{equation}\label{e3.15}
\begin{aligned}
\int_{\Omega}w^2T_k(D^2w)\nabla \varphi\cdot\nabla\varphi\,\mathrm{d}x\ge \theta\int_{\Omega}\Big[\varphi^2-\Big(\int_{\Omega}\varphi\mathrm{d}\nu\Big)^2\Big]\mathrm{d}\nu,
\end{aligned}
\end{equation}
where the constant $\theta>0$ depends on $k,q$ and $\Omega$.
\end{lemma}

\begin{proof}
Consider the following Dirichlet problem
\begin{equation}\label{e3.16}
\left\{
\begin{aligned}
&\sigma_k(-D^2\phi)=1,~\phi>0 &&\quad\text{in}~~\Omega,\\
&\phi=0&&\quad \text{on}~~\partial\Omega.
\end{aligned}
\right.
\end{equation}
By \cite[Theorem 3.4]{Wang09}, \eqref{e3.16} admits a solution $\phi\in C^{3,\alpha}(\overline{\Omega})$ for some $\alpha\in (0,1)$.
Since $T_k(D^2w)$ is divergence free, G{\aa}rding's inequality gives
\begin{equation*}
\begin{aligned}
-\mathrm{div}[T_k(D^2w)\nabla\phi]&=T_k^{ij}(D^2w)(-\partial_{ij}\phi)\\
&\ge k\sigma_k(D^2w)^{\frac{k-1}{k}}\sigma_k(-D^2\phi)^{\frac{1}{k}}\\
&=k\mathcal{S}^{\frac{k-1}{k}}\left|w\right|^{\frac{(k-1)(q-1)}{k}}.
\end{aligned}
\end{equation*}
For every $\varphi\in C^{\infty}_0(\Omega)$ integration by parts yields
\begin{equation*}
\begin{aligned}
\int_{\Omega}T_k(D^2w)\nabla\varphi\cdot\nabla\varphi\,\mathrm{d}x
=\int_{\Omega}\phi^2T_k(D^2w)\nabla\Big(\frac{\varphi}{\phi}\Big)\cdot\nabla\Big(\frac{\varphi}{\phi}\Big)\mathrm{d}x
-\int_{\Omega}\phi^{-1}\mathrm{div}[T_k(D^2w)\nabla\phi]\varphi^2\,\mathrm{d}x.
\end{aligned}
\end{equation*}
Dropping the nonnegative first term gives
\begin{equation}\label{e3.17}
\begin{aligned}
\int_{\Omega}T_k(D^2w)\nabla\varphi\cdot\nabla\varphi\,\mathrm{d}x\ge k\mathcal{S}^{\frac{k-1}{k}}\int_{\Omega}\frac{\varphi^2}{\phi}\left|w\right|^{\frac{(k-1)(q-1)}{k}}\mathrm{d}x.
\end{aligned}
\end{equation}

\medbreak
Let $\mathcal{H}^{(k)}_w$ be the completion of $C^{\infty}_0(\Omega)$ with respect to the norm defined by
$$\left\|\varphi\right\|_{\mathcal{H}_w^{(k)}}^2:=\int_{\Omega}T_k(D^2w)\nabla\varphi\cdot\nabla\varphi\,\mathrm{d}x.$$
We claim that the embedding
\begin{equation}\label{e3.18}
\begin{aligned}
\mathcal{H}^{(k)}_w\hookrightarrow\hookrightarrow L^2(\Omega,\left|w\right|^{q-2})
\end{aligned}
\end{equation}
is compact. Since $\phi$ is smooth up to the boundary and $-w$ is positive and superharmonic, the interior ball condition and the comparison
principle give
$$\phi(x)\le C\mathrm{dist}(x,\partial\Omega),\quad \left|w(x)\right|\ge c\mathrm{dist}(x,\partial\Omega).$$
Thus, for $q>1$,
$$\frac{\left|w\right|^{q-2}}{\left|w\right|^{\frac{(k-1)(q-1)}{k}}/\phi}=\frac{\phi}{|w|}|w|^{\frac{q-1}{k}}\to 0\quad \text{as}~~\mathrm{dist}(x,\partial\Omega)\to 0.$$
Combined with \eqref{e3.17}, we see that for any $\varepsilon>0$, there exists $\Omega_{\varepsilon}\Subset\Omega$ such that
\begin{equation*}
\begin{aligned}
\int_{\Omega\setminus \Omega_{\varepsilon}}|w|^{q-2}\varphi^2\mathrm{d}x\le \varepsilon\left\|\varphi\right\|_{\mathcal{H}^{(k)}_w}^2.
\end{aligned}
\end{equation*}
Since $T_k(D^2w)$ is uniformly positive definite on each compact subset of $\Omega$, the Rellich compactness theorem and this boundary estimate prove \eqref{e3.18}.

\medbreak
The equation for $w$ gives
$$\mathrm{div}[T_k(D^2w)\nabla w]=k\mathcal{S}|w|^{q-1}.$$
Expanding $\nabla(w\varphi)$ and integrating by parts, we obtain
\begin{equation*}
\begin{aligned}
\int_{\Omega}T_k(D^2w)\nabla (w\varphi)\cdot\nabla(w\varphi)\mathrm{d}x=k\mathcal{S}\int_{\Omega}|w|^q\varphi^2\mathrm{d}x+\int_{\Omega}w^2T_k(D^2w)\nabla\varphi\cdot\nabla\varphi\,\mathrm{d}x.
\end{aligned}
\end{equation*}
If $\varphi$ does not have compact support, we first replace $|w|\varphi$ by $(|w|-\varepsilon)_+\varphi$ on the left and then let \(\varepsilon\downarrow0\).

\medbreak
Suppose now that \eqref{e3.15} fails. Subtracting the mean and normalizing, we obtain a sequence $\{\varphi_j\}$ such that
\begin{equation*}
\begin{aligned}
\int_{\Omega}\varphi_j\mathrm{d}\nu=0, \quad \int_{\Omega}\varphi_j^2\mathrm{d}\nu=1, \quad \int_{\Omega}w^2T_k(D^2w)\nabla \varphi_j\cdot\nabla\varphi_j\mathrm{d}x\to 0.
\end{aligned}
\end{equation*}
The preceding identity shows that $\{w\varphi_j\}$ is bounded in $\mathcal{H}^{(k)}_w$. By \eqref{e3.18}, after passing to a subsequence, we have
\begin{equation*}
\begin{aligned}
w\varphi_j\to w\varphi\quad \text{in}~~L^2(\Omega;|w|^{q-2}).
\end{aligned}
\end{equation*}
This is equivalent to $\varphi_j\to \varphi$ in $L^2(\Omega;|w|^q)$. Hence,
\begin{equation*}
\begin{aligned}
\int_{\Omega}\varphi\mathrm{d}\nu=0, \quad \int_{\Omega}\varphi^2\mathrm{d}\nu=1.
\end{aligned}
\end{equation*}
On each compact subset of $\Omega$, the matrix $w^2T_k(D^2w)$ is uniformly positive definite. It follows that $\nabla \varphi=0$ almost everywhere
in $\Omega$. Thus $\varphi$ is constant, contradicting the two identities above. This completes the proof of \eqref{e3.15}.
\end{proof}

\medbreak
\noindent\textbf{The proof of Theorem \ref{thm1.3}}. For $ 1\le q\le\frac{k+1}{2}$, we repeat the first part of the proof of Theorem \ref{thm1.1}. For $\frac{k+1}{2}<q\le k+1$ , we use \eqref{e3.15} in place of Lemma \ref{lem3.1} in the second part of that proof. We obtain
\begin{equation*}
\begin{aligned}
\int_{\Omega}(-u)\sigma_k(D^2u)\,\mathrm{d}x-S_{k,q}\left\|u\right\|_{L^q(\Omega)}^{k+1}\ge \mathcal{C}_{k,q}(\Omega)\inf_{w\in\mathcal{M}_{k,q}}d_k(u,w)
\end{aligned}
\end{equation*}
for every $u\in\Phi_0^k(\Omega)$ and $q\in[1,k+1]$. This completes the proof.\qed

\medbreak
For $1\le q\le \frac{k+1}{2}$, we may take $\mathcal{C}_{k,q}=1$. For $k=n$ and $\frac{n+1}{2}<q\le n+1$, the proof gives an explicit constant independent of $\Omega$. For $2\le k<n$ and $\frac{k+1}{2}<q\le k+1$, the constant depends on $\Omega$ through \eqref{e3.15}.

\section{The proof of Theorem \ref{thm1.2}}

We now turn to the proof of Theorem \ref{thm1.2}.

\medbreak
Throughout this section, $\Omega\subset\mathbb{R}^n$ is a bounded convex domain, $q>n+1$, and $w$ is the $L^q(\Omega)$-normalized solution of the Dirichlet problem \eqref{e1.2} with $k=n$. As before, by homogeneity we may assume that $u\in\Phi^n_0(\Omega)$ satisfies $\left\|u\right\|_{L^q(\Omega)}=1$. We write
$$v:=-u, \quad \mathcal{S}:=S_{n,q}(\Omega), \quad \mathcal{D}(u):=\mathcal{E}_n(u)-\mathcal{S}$$
and define
\begin{equation*}
\begin{aligned}
D_{w}(u)&:=\mathcal{E}_n(u)-\mathcal{E}_n(w)+(n+1)\int_{\Omega}(u-w)\det D^2w\,\mathrm{d}x\\
&=\mathcal{E}_n(u)-\mathcal{S}+(n+1)\mathcal{S}\Big(1-\int_{\Omega}v\left|w\right|^{q-1}\mathrm{d}x\Big).
\end{aligned}
\end{equation*}
Integrating by parts in \eqref{e3.4}, we obtain
\begin{equation}\label{e4.1}
\begin{aligned}
\int_{\Omega}\left|w\right|\mathrm{d}\mu_j=\int_{\Omega}v\,\mathrm{d}\mu_{j+1},\quad j=0,1,\cdots,n-1.
\end{aligned}
\end{equation}
Here and in what follows, we use the notation $\mu_j$ for the normalized mixed Monge-Amp\`{e}re measures associated with $u$ and $w$ from Section 3.
A second application of \eqref{e3.4} gives
\begin{equation*}
\begin{aligned}
\int_{\Omega}(w-u)(\mathrm{d}\mu_j-\mathrm{d}\mu_{j+1})&=\frac{1}{n}\int_{\Omega}(w-u)\mathrm{div}(M_j\nabla(u-w))\mathrm{d}x\\
&=\frac{1}{n}\int_{\Omega}M_j\nabla(u-w)\cdot\nabla (u-w)\mathrm{d}x\ge 0.
\end{aligned}
\end{equation*}
Using this nonnegativity and \eqref{e4.1}, we find that
\begin{equation*}
\begin{aligned}
d(u,w)&=\sum_{j=0}^{n-1}\int_{\Omega}(w-u)(\mathrm{d}\mu_j-\mathrm{d}\mu_{j+1})\\
&\le \sum_{j=0}^{n-1}(j+1)\int_{\Omega}(w-u)(\mathrm{d}\mu_j-\mathrm{d}\mu_{j+1})\\
&=\mathcal{E}_n(u)+n\mathcal{E}_n(w)-(n+1)\int_{\Omega}v\mathrm{d}\mu_n=D_w(u).
\end{aligned}
\end{equation*}
Since $1\le j+1\le n$, the two sums satisfy
\begin{equation}\label{e4.2}
\begin{aligned}
d(u,w)\le D_w(u)\le nd(u,w).
\end{aligned}
\end{equation}
Keeping only the last term of the weighted sum yields
\begin{equation}\label{e4.3}
\begin{aligned}
D_w(u)\ge n\int_{\Omega}(w-u)(\mathrm{d}\mu_{n-1}-\mathrm{d}\mu_n)\ge\int_{\Omega}\mathrm{cof}(D^2w)\nabla(u-w)\cdot\nabla (u-w)\mathrm{d}x.
\end{aligned}
\end{equation}

\medbreak
Let $\mathcal{H}_w$ be the completion of $C^{\infty}_0(\Omega)$ with respect to the norm defined by
$$\left\|\varphi\right\|_{\mathcal{H}_w}^2:=\int_{\Omega}\mathrm{cof}(D^2w)\nabla\varphi\cdot\nabla\varphi\,\mathrm{d}x.$$
The following lemma provides a spectral gap result for the linearized operator.

\begin{lemma}\label{lem4.1}
Suppose that $\varphi\in \mathcal{H}_w$ and satisfies $\langle \left|w\right|^{q-1},\varphi\rangle_{L^2}=0$. Then we have
\begin{equation*}
\begin{aligned}
\int_{\Omega}\mathrm{cof}(D^2w)\nabla\varphi\cdot\nabla\varphi\mathrm{d}x\ge (n+q+1)\mathcal{S}\int_{\Omega}\left|w\right|^{q-2}\varphi^2\mathrm{d}x.
\end{aligned}
\end{equation*}
\end{lemma}

\begin{proof}
By density, it suffices to consider functions $\varphi\in C^{\infty}_0(\Omega)$ satisfying the orthogonality condition. We use the identity
$$\mathrm{cof}(D^2w)\nabla\varphi\cdot\nabla\varphi
=w^2\Big[\mathrm{cof}(D^2w)\nabla\Big(\frac{\varphi}{w}\Big)\cdot\nabla\Big(\frac{\varphi}{w}\Big)\Big]+\mathrm{cof}(D^2w)\nabla w\cdot\nabla\Big(\frac{\varphi^2}{w}\Big).$$
Since $\mathrm{div}\big[\mathrm{cof}(D^2w)\nabla w\big]=n\mathcal{S}\left|w\right|^{q-1}$, integration by parts gives
\begin{equation}\label{e4.4}
\begin{aligned}
\int_{\Omega}\mathrm{cof}(D^2w)\nabla\varphi\cdot\nabla\varphi\mathrm{d}x=n\mathcal{S}\int_{\Omega}\left|w\right|^{q-2}\varphi^2\mathrm{d}x+
\int_{\Omega}w^2\mathrm{cof}(D^2w)\nabla\Big(\frac{\varphi}{w}\Big)\cdot\nabla\Big(\frac{\varphi}{w}\Big)\mathrm{d}x.
\end{aligned}
\end{equation}
The function $f=-\frac{\varphi}{w}$ has mean zero with respect to $|w|^q\mathrm{d}x$. Applying Lemma \ref{lem3.1} to $f$, we obtain
\begin{equation}\label{e4.5}
\begin{aligned}
\int_{\Omega}w^2\mathrm{cof}(D^2w)\nabla\Big(\frac{\varphi}{w}\Big)\cdot\nabla\Big(\frac{\varphi}{w}\Big)\mathrm{d}x\ge (q+1)\mathcal{S}\int_{\Omega}\left|w\right|^{q-2}\varphi^2\mathrm{d}x.
\end{aligned}
\end{equation}
To justify this application, we may first work on $\{-w>\varepsilon\}$ and then let $\varepsilon\downarrow0$. Combining \eqref{e4.5} and \eqref{e4.4} proves the claim.
\end{proof}

We next establish the analogue of \eqref{e3.18} for an arbitrary bounded convex domain.

\begin{lemma}\label{lem4.2}
The weighted energy space $\mathcal{H}_w$ is compactly embedded in $L^2(\Omega;\left|w\right|^{q-2})$.
\end{lemma}

\begin{proof}
Choose a suitable $R>0$ such that $\Omega\subset B_R$. Since $\mathrm{div}(\mathrm{cof}(D^2w)x)=\mathrm{tr}(\mathrm{cof}(D^2w))$, integration by parts and the
Cauchy-Schwarz inequality give, for every $\varphi\in C^{\infty}_0(\Omega)$,
\begin{equation*}
\begin{aligned}
\int_{\Omega}\mathrm{tr}(\mathrm{cof}(D^2w))\varphi^2\mathrm{d}x&=-2\int_{\Omega}\varphi\mathrm{cof}(D^2w)x\cdot\nabla\varphi\,\mathrm{d}x\\
&\le 2\int_{\Omega}|\varphi|\big|(\mathrm{cof}(D^2w))^{\frac{1}{2}}x\big|\big|(\mathrm{cof}(D^2w))^{\frac{1}{2}}\nabla \varphi\big|\mathrm{d}x\\
&\le 2\Big(\int_{\Omega}\varphi^2\mathrm{cof}(D^2w)x\cdot x\,\mathrm{d}x\Big)^{\frac{1}{2}}\Big(\int_{\Omega}\mathrm{cof}(D^2w)\nabla\varphi\cdot \nabla\varphi\,\mathrm{d}x\Big)^{\frac{1}{2}}.
\end{aligned}
\end{equation*}
Since $\mathrm{cof}(D^2w)x\cdot x\le R^2\mathrm{tr}(\mathrm{cof}(D^2w))$, it follows that
\begin{equation}\label{e4.6}
\begin{aligned}
\int_{\Omega}\mathrm{tr}(\mathrm{cof}(D^2w))\varphi^2\mathrm{d}x\le 4R^2\left\|\varphi\right\|_{\mathcal{H}_w}^2.
\end{aligned}
\end{equation}
The arithmetic-geometric mean inequality applied to the eigenvalues of $\mathrm{cof}(D^2w)$ gives
\begin{equation*}
\begin{aligned}
\mathrm{tr}(\mathrm{cof}(D^2w))\ge n\det(\mathrm{cof}(D^2w))^{\frac{1}{n}}=n(\det D^2w)^{\frac{n-1}{n}}=n\mathcal{S}^{\frac{n-1}{n}}\left|w\right|^{\frac{(n-1)(q-1)}{n}}.
\end{aligned}
\end{equation*}
Combining this bound with \eqref{e4.6}, we obtain
\begin{equation}\label{e4.7}
\begin{aligned}
\int_{\Omega}\left|w\right|^{\frac{(n-1)(q-1)}{n}}\varphi^2\mathrm{d}x\le C\left\|\varphi\right\|_{\mathcal{H}_w}^2.
\end{aligned}
\end{equation}
Because $q>n+1$, the exponent $q-2$ exceeds $\frac{(n-1)(q-1)}{n}$ by $\frac{q-n-1}{n}>0$. Thus \eqref{e4.7} implies that
\begin{equation}\label{e4.8}
\begin{aligned}
\int_{\{\left|w\right|<\varepsilon\}}\left|w\right|^{q-2}\varphi^2\mathrm{d}x\le C\varepsilon^{\frac{q-n-1}{n}}\left\|\varphi\right\|_{\mathcal{H}_w}^2
\end{aligned}
\end{equation}
for all sufficiently small $\varepsilon>0$. On $\big\{\left|w\right|\ge \varepsilon\big\}\Subset\Omega$, the matrix $\mathrm{cof}(D^2w)$ is uniformly positive
definite. Hence, the Rellich compactness theorem gives interior compactness, and \eqref{e4.8} controls the contribution near the boundary. This completes the proof.
\end{proof}

Since $w$ vanishes on $\partial\Omega$, we need a separate estimate for the contribution to $\|u-w\|_{L^q(\Omega)}^q$ from the region where $\frac{v}{\left|w\right|}$ is large.

\begin{lemma}\label{lem4.3}
There exists a constant $C>0$ depending on $\Omega$ such that
\begin{equation*}
\begin{aligned}
\left\|(v-2|w|)_+\right\|_{L^{\infty}(\Omega)}^{n+1}\le C d(u,w).
\end{aligned}
\end{equation*}
\end{lemma}

\begin{proof}
For $t>0$, the weighted comparison principle for mixed Monge-Amp\`ere measures in \cite[Corollary 3.1]{Le26} gives
\begin{equation*}
\begin{aligned}
&\int_{\{v>t|w|\}}\left|w\right|\mathrm{d}\mu_0\ge t^n\int_{\{v>t|w|\}}\left|w\right|\mathrm{d}\mu_n,\\
&\int_{\{v<t|w|\}}\left|w\right|\mathrm{d}\mu_0\le t^n\int_{\{v<t|w|\}}\left|w\right|\mathrm{d}\mu_n.
\end{aligned}
\end{equation*}
We decompose $v-|w|$ as
\begin{equation*}
\begin{aligned}
v-\left|w\right|&=(v-2|w|)_++(v-|w|)_+-(v-2|w|)_+-(\left|w\right|-v)_+\\
&=(v-2|w|)_++\int_1^2\left|w\right|\mathbf{1}_{\{v>t|w|\}}\mathrm{d}t-\int_0^1\left|w\right|\mathbf{1}_{\{v<t|w|\}}\mathrm{d}t.
\end{aligned}
\end{equation*}
Integrating this identity and applying the comparison inequalities, we obtain
\begin{equation}\label{e4.9}
\begin{aligned}
d(u,w)&=\int_{\Omega}(v-2|w|)_+(\mathrm{d}\mu_0-\mathrm{d}\mu_n)\\
&\quad +\int_1^2\int_{\{v>t|w|\}}\left|w\right|(\mathrm{d}\mu_0-\mathrm{d}\mu_n)\mathrm{d}t-
\int_0^1\int_{\{v<t|w|\}}\left|w\right|(\mathrm{d}\mu_0-\mathrm{d}\mu_n)\mathrm{d}t\\
&\ge \int_{\Omega}(v-2|w|)_+(\mathrm{d}\mu_0-\mathrm{d}\mu_n).
\end{aligned}
\end{equation}
A second application of the comparison principle gives
\begin{equation*}
\begin{aligned}
\int_{\{v>2\left|w\right|+s\}}\mathrm{d}\mu_0\ge 2^n\int_{\{v>2\left|w\right|+s\}}\mathrm{d}\mu_n
\end{aligned}
\end{equation*}
for every $s>0$. Integrating in $s$ over $(0,\infty)$, we find that
\begin{equation*}
\begin{aligned}
\int_{\Omega}(v-2|w|)_+\mathrm{d}\mu_0\ge 2^n\int_{\Omega}(v-2|w|)_+\mathrm{d}\mu_n.
\end{aligned}
\end{equation*}
Together with \eqref{e4.9}, this yields
\begin{equation}\label{e4.10}
\begin{aligned}
d(u,w)\ge (1-2^{-n})\int_{\Omega}(v-2|w|)_+\mathrm{d}\mu_0.
\end{aligned}
\end{equation}

\medbreak
Let $H:=\left\|(v-2|w|)_+\right\|_{L^{\infty}(\Omega)}$. The conclusion is immediate if $H=0$. Otherwise, choose $x_0\in\Omega$
such that $v(x_0)-2\left|w(x_0)\right|=H$ and set $G:=\{v-2|w|>H/2\}\Subset\Omega$. Let $\ell$ be an affine function supporting the convex function $2w-H/2$ at $x_0$. Then $u\ge\ell$ on $\partial G$ and $u(x_0)=\ell(x_0)-H/2$. The supporting plane argument in the proof of the Aleksandrov maximum principle gives
$$B_{\frac{H}{2\mathrm{diam}(\Omega)}}(\nabla\ell)\subset \partial u(G).$$
Consequently,
$$\int_{G}\mathrm{d}\mu_0\ge C(\Omega)H^n.$$
Since $v-2|w|>H/2$ on $G$, \eqref{e4.10} implies that
\begin{equation*}
\begin{aligned}
d(u,w)\ge \frac{(1-2^{-n})H}{2}\int_{G}\mathrm{d}\mu_0\ge C(\Omega)H^{n+1}.
\end{aligned}
\end{equation*}
This completes the proof.
\end{proof}

Consider a sequence $\{u_j\}\subset\mathbf{E}^n_0(\Omega)$ such that
\begin{equation}\label{e4.11}
\begin{aligned}
\left\|u_j\right\|_{L^q(\Omega)}=1,\quad u_j\ne w, \quad \mathcal{E}_n(u_j)\to\mathcal{S}.
\end{aligned}
\end{equation}
The Aleksandrov-type estimate in \cite[Theorem 2.16]{Le26} gives
\begin{equation*}
\begin{aligned}
\left|u_j(x)\right|^{n+1}\le C(\Omega)\mathrm{dist}(x,\partial\Omega)\mathcal{E}_n(u_j).
\end{aligned}
\end{equation*}
This bound controls $u_j$ near the boundary. Interior compactness of convex functions then gives uniform convergence along a subsequence.
By weak convergence of Monge-Amp\`ere measures and lower semicontinuity of the energy $\mathcal{E}_n(u)$, every subsequential limit is a normalized extremal.
Uniqueness therefore gives
\begin{equation}\label{e4.12}
\begin{aligned}
u_j\to w\quad \text{in}~~C(\overline{\Omega}).
\end{aligned}
\end{equation}
Set $v_j:=-u_j$ and define
$$t_j^2:=D_w(u_j)=\mathcal{E}_n(u_j)-\mathcal{S}+(n+1)\mathcal{S}\Big(1-\int_{\Omega}\left|w\right|^{q-1}v_j\Big),\quad h_j:=\frac{v_j-|w|}{t_j}.$$
It follows from \eqref{e4.11} and \eqref{e4.12} that $t_j\to 0$. Moreover, \eqref{e4.2} and \eqref{e4.3} imply
\begin{equation}\label{e4.13}
\begin{aligned}
d(u_j,w)\le t_j^2,\quad \left\|h_j\right\|^2_{\mathcal{H}_w}\le 1.
\end{aligned}
\end{equation}
By Lemma \ref{lem4.2}, after passing to a subsequence, we have
\begin{equation}\label{e4.14}
\begin{aligned}
h_j\rightharpoonup h\quad \text{in}~~\mathcal{H}_w,\quad h_j\to h\quad\text{in}~~L^2(\Omega;\left|w\right|^{q-2}).
\end{aligned}
\end{equation}
H\"older's inequality and the definition of $t_j$ give
\begin{equation*}
\begin{aligned}
0\le \Big|\int_{\Omega}\left|w\right|^{q-1}h_j\mathrm{d}x\Big|=t_j^{-1}\Big(1-\int_{\Omega}\left|w\right|^{q-1}v_j\mathrm{d}x\Big)\le \frac{t_j}{(n+1)\mathcal{S}}\to 0.
\end{aligned}
\end{equation*}
This implies that the limit function $h$ is orthogonal to $w$ in $L^2(\Omega;\left|w\right|^{q-2})$. Next, we establish a local stability estimate.

\begin{lemma}\label{lem4.4}
Every sequence $\{u_j\}$ satisfying \eqref{e4.11} obeys the local stability estimate
\begin{equation*}
\begin{aligned}
\liminf_{j\to\infty}\frac{\mathcal{E}_n(u_j)-\mathcal{S}}{d(u_j,w)}\ge \frac{n+2}{n+q+1}.
\end{aligned}
\end{equation*}
\end{lemma}

\begin{proof}
We first pass to a subsequence realizing the lower limit and then extract a further subsequence satisfying \eqref{e4.14}. We begin by showing that
\begin{equation}\label{e4.15}
\begin{aligned}
\left\|u_j-w\right\|_{L^q(\Omega)}^q=o(t_j^2).
\end{aligned}
\end{equation}
Note that
$$\left|u_j-w\right|\le 2\big(v_j-2|w|\big)_+\quad \text{on}~~\big\{v_j>4|w|\big\}. $$
Since $q>n+1$, Lemma \ref{lem4.3} and \eqref{e4.13} yield
\begin{equation*}
\begin{aligned}
\int_{\big\{v_j>4|w|\big\}}\left|v_j-|w|\right|^{q}\mathrm{d}x\le C\big\|\big(v_j-2|w|\big)_+\big\|_{L^{\infty}(\Omega)}^q\le Cd(u_j,w)^{\frac{q}{n+1}}=o(t_j^2).
\end{aligned}
\end{equation*}
On the complementary set,
\begin{equation*}
\begin{aligned}
t_j^{-2}\int_{\big\{v_j\le 4|w|\big\}}\left|v_j-|w|\right|^{q}\mathrm{d}x=\int_{\big\{v_j\le 4|w|\big\}}\Big|\frac{v_j}{|w|}-1\Big|^{q-2}\left|w\right|^{q-2}h_j^2\mathrm{d}x.
\end{aligned}
\end{equation*}
The function $\mathbf{1}_{\{v_j\le 4|w|\}}\big|\frac{v_j}{|w|}-1\big|^{q-2}$ is bounded by $3^{q-2}$ and converges pointwise to zero in $\Omega$ by \eqref{e4.12}. The strong convergence in \eqref{e4.14} therefore gives
\begin{equation*}
\begin{aligned}
\int_{\big\{v_j\le 4|w|\big\}}\left|v_j-|w|\right|^{q}\mathrm{d}x=o(t_j^2).
\end{aligned}
\end{equation*}
Adding the two estimates proves \eqref{e4.15}.

\medbreak
For $a\ge0$ and $a+b\ge0$, Taylor's formula gives
\begin{equation*}
\begin{aligned}
\Big|(a+b)^q-a^q-qa^{q-1}b-\frac{q(q-1)}{2}a^{q-2}b^2\Big|\le C_q(a^{q-3}|b|^{3}+\left|b\right|^q).
\end{aligned}
\end{equation*}
We apply this estimate with $a=\left|w\right|$ and $b=v_j-|w|$. By H\"older's inequality, \eqref{e4.14} and \eqref{e4.15},
\begin{equation*}
\begin{aligned}
\int_{\Omega}\left|w\right|^{q-3}\left|v_j-|w|\right|^3\mathrm{d}x\le \Big(\int_{\Omega}\left|w\right|^{q-2}\left|v_j-|w|\right|^2\mathrm{d}x\Big)^{\frac{q-3}{q-2}}
\Big(\int_{\Omega}\left|v_j-|w|\right|^q\mathrm{d}x\Big)^{\frac{1}{q-2}}=o(t_j^2).
\end{aligned}
\end{equation*}
Using the normalization of $v_j$ and $w$, we obtain
\begin{equation*}
\begin{aligned}
0=\int_{\Omega}\big(v_j^q-\left|w\right|^q\big)\mathrm{d}x= q\int_{\Omega}|w|^{q-1}(v_j-|w|)\mathrm{d}x+\frac{q(q-1)}{2}\int_{\Omega}\left|w\right|^{q-2}(u_j-w)^2\mathrm{d}x+o(t_j^2).
\end{aligned}
\end{equation*}
Dividing by $qt_j^2$ and using \eqref{e4.14}, we conclude that
\begin{equation}\label{e4.16}
\begin{aligned}
t_j^{-2}\Big(1-\int_{\Omega}\left|w\right|^{q-1}v_j\mathrm{d}x\Big)\to \frac{q-1}{2}\int_{\Omega}|w|^{q-2}h^2\mathrm{d}x\quad \text{as}~~j\to\infty.
\end{aligned}
\end{equation}

\medbreak
The argument leading to \eqref{e4.2} gives, for all $\varphi_1,\varphi_2\in\mathbf{E}^n_0(\Omega)$,
\begin{equation*}
\begin{aligned}
\mathcal{E}_n(\varphi_1)\ge \mathcal{E}_n(\varphi_2)-(n+1)\int_{\Omega}(\varphi_1-\varphi_2)\mathrm{d}\mu_{\mathrm{MA}}[\varphi_2],
\end{aligned}
\end{equation*}
where $\mathrm{d}\mu_{\mathrm{MA}}[\varphi_2]$ stands for the Monge-Amp\`{e}re measure determined by $\varphi_2$. By definition of $D_w$, for every $\phi\in \mathbf{E}^n_0(\Omega)$, we have
\begin{equation}\label{e4.17}
\begin{aligned}
D_w(u)\ge D_w(\phi)-(n+1)\int_{\Omega}(u-\phi)\big(\mathrm{d}\mu_{\mathrm{MA}}[\phi]-\mathrm{d}\mu_{\mathrm{MA}}[w]\big).
\end{aligned}
\end{equation}
Fix $\varphi\in C^{\infty}_0(\Omega)$ and set $\phi_j:=w-t_j\varphi$. Since $D^2w$ is uniformly positive definite on $\mathrm{supp}\varphi$,
$\phi_j$ is convex for all sufficiently large $j$. Expanding the energy at $w$, we obtain
\begin{equation*}
\begin{aligned}
\mathcal{E}_n(\phi_j)=\mathcal{E}_n(w)+(n+1)t_j\int_{\Omega}\varphi\,\mathrm{d}\mu_{\mathrm{MA}}[w]
+\frac{(n+1)t_j^2}{2}\int_{\Omega}\mathrm{cof}(D^2w)\nabla\varphi\cdot\nabla\varphi\,\mathrm{d}x+o(t_j^2),
\end{aligned}
\end{equation*}
it follows that
\begin{equation}\label{e4.18}
\begin{aligned}
\frac{D_w(\phi_j)}{t_j^2}\to \frac{n+1}{2}\int_{\Omega}\mathrm{cof}(D^2w)\nabla\varphi\cdot\nabla\varphi\,\mathrm{d}x\quad \text{as}~~j\to\infty.
\end{aligned}
\end{equation}
Expanding the determinant gives
\begin{equation}\label{e4.19}
\begin{aligned}
\mathrm{d}\mu_{\mathrm{MA}}[\phi_j]-\mathrm{d}\mu_{\mathrm{MA}}[w]=-t_j\mathrm{div}(\text{cof}(D^2w)\nabla\varphi)\mathrm{d}x+R_j(x)\mathrm{d}x,
\end{aligned}
\end{equation}
where the remainder $R_j$ satisfies $\mathrm{supp}~R_j\subset\mathrm{supp}~\varphi$ and $\|R_j\|_{L^{\infty}(\Omega)}\le C_{w,\varphi}t_j^2$. Multiplying \eqref{e4.17} by $t_j^{-2}$ and noting that $u_j-\phi_j=-t_j(h_j-\varphi)$ and $D_w(u_j)=t_j^2$, we obtain
\begin{equation*}
\begin{aligned}
1\ge t_j^{-2}D_w(\phi_j)+(n+1)t_j^{-1}\int_{\Omega}(h_j-\varphi)\big(\mathrm{d}\mu_{\mathrm{MA}}[\phi_j]-\mathrm{d}\mu_{\mathrm{MA}}[w]\big).
\end{aligned}
\end{equation*}
We pass to the limit as $j\to\infty$ using \eqref{e4.14}, \eqref{e4.18} and \eqref{e4.19}. This gives
\begin{equation*}
\begin{aligned}
1&\ge \frac{n+1}{2}\int_{\Omega}\mathrm{cof}(D^2w)\nabla\varphi\cdot\nabla\varphi\,\mathrm{d}x
+(n+1)\int_{\Omega}\mathrm{cof}(D^2w)\nabla(h-\varphi)\cdot\nabla\varphi\,\mathrm{d}x\\
&=(n+1)\int_{\Omega}\mathrm{cof}(D^2w)\nabla h\cdot\nabla\varphi\,\mathrm{d}x-\frac{n+1}{2}\int_{\Omega}\mathrm{cof}(D^2w)\nabla\varphi\cdot\nabla\varphi\,\mathrm{d}x.
\end{aligned}
\end{equation*}
By density, we can approximate $h$ in $\mathcal{H}_w$ by functions in $C^{\infty}_0(\Omega)$. Passing to the limit in the preceding inequality yields
\begin{equation*}
\begin{aligned}
\frac{n+1}{2}\int_{\Omega}\mathrm{cof}(D^2w)\nabla h\cdot\nabla h\mathrm{d}x\le 1.
\end{aligned}
\end{equation*}
The orthogonality of $h$ to $w$ allows us to apply Lemma \ref{lem4.1}, which gives
\begin{equation}\label{e4.20}
\begin{aligned}
\mathcal{S}\int_{\Omega}\left|w\right|^{q-2}h^2\mathrm{d}x\le \frac{2}{(n+1)(n+q+1)}.
\end{aligned}
\end{equation}
By the definition of $t_j$ and \eqref{e4.16}, we have
\begin{equation*}
\begin{aligned}
\frac{\mathcal{E}_n(u_j)-\mathcal{S}}{t_j^2}\to 1-\frac{(n+1)(q-1)\mathcal{S}}{2}\int_{\Omega}\left|w\right|^{q-2}h^2\mathrm{d}x\quad \text{as}~~j\to\infty.
\end{aligned}
\end{equation*}
It follows from \eqref{e4.20} that
\begin{equation*}
\begin{aligned}
\liminf_{j\to\infty}\frac{\mathcal{E}_n(u_j)-\mathcal{S}}{t_j^2}\ge \frac{n+2}{n+q+1}.
\end{aligned}
\end{equation*}
By \eqref{e4.2}, we see $d(u_j,w)\le D_w(u_j)=t_j^2$. This completes the proof.
\end{proof}

\medbreak
\noindent\textbf{The proof of Theorem \ref{thm1.2}}. By Lemma \ref{lem4.4}, there exists $\varepsilon_0=\varepsilon_0(n,q,\Omega)$ such that whenever $\mathcal{E}_n(u)-\mathcal{S}<\varepsilon_0$, we have
\begin{equation}\label{e4.21}
\begin{aligned}
\mathcal{E}_n(u)-\mathcal{S}\ge \frac{n+2}{2(n+q+1)}d(u,w).
\end{aligned}
\end{equation}
On the other hand, \eqref{e4.2} yields
\begin{equation*}
\begin{aligned}
d(u,w)\le \mathcal{E}_n(u)-\mathcal{S}+(n+1)\mathcal{S}\Big(1-\int_{\Omega}\left|w\right|^{q-1}v\mathrm{d}x\Big)\le \mathcal{E}_n(u)-\mathcal{S}+(n+1)\mathcal{S}.
\end{aligned}
\end{equation*}
Thus, if $\mathcal{E}_n(u)-\mathcal{S}\ge \varepsilon_0$, then
\begin{equation}\label{e4.22}
\begin{aligned}
\mathcal{E}_n(u)-\mathcal{S}\ge \frac{\varepsilon_0}{\varepsilon_0+(n+1)\mathcal{S}}d(u,w).
\end{aligned}
\end{equation}
Combining \eqref{e4.21} and \eqref{e4.22} and setting
$$\mathcal{C}_{n,q}(\Omega):=\min\Big\{\frac{n+2}{2(n+q+1)}, \frac{\varepsilon_0}{\varepsilon_0+(n+1)\mathcal{S}}\Big\},$$
we immediately obtain
\begin{equation*}
\begin{aligned}
\mathcal{E}_n(u)-\mathcal{S}\ge \mathcal{C}_{n,q}d(u,w).
\end{aligned}
\end{equation*}
Finally, removing the normalization by homogeneity gives
\begin{equation*}
\begin{aligned}
\mathcal{E}_n(u)-\mathcal{S}\left\|u\right\|_{L^q(\Omega)}^{n+1}\ge \mathcal{C}_{n,q}\inf_{w\in\mathcal{M}_{n,q}}d(u,w)
\end{aligned}
\end{equation*}
for every $u\in \mathbf{E}^n_0(\Omega)$ and $q\in (n+1,\infty)$. This completes the proof.\qed

\bigbreak
\noindent\textbf{Acknowledgements}. The author is deeply grateful to Professor Shi-Zhong Du for his advice, constant support and encouragement. During the preparation of this work, the author used ChatGPT-6.2 Astra to assist with calculations, check mathematical derivations, and improve the clarity and readability of the manuscript. The author takes full responsibility for the content of this paper.

\end{document}